\documentclass[12pt,a4paper]{article}

\usepackage[T1]{fontenc}
\usepackage[utf8]{inputenc}
\usepackage{lmodern}
\usepackage[margin=1in]{geometry}
\usepackage{amsmath,amssymb,amsthm,mathtools}
\usepackage{graphicx}
\usepackage[dvipsnames]{xcolor}
\usepackage{float,subcaption}
\usepackage{comment}
\usepackage[makeroom]{cancel}
\usepackage{tikz}
\usetikzlibrary{shapes.multipart,automata,positioning,arrows}
\usepackage[colorlinks=true,linkcolor=blue,citecolor=blue,urlcolor=blue]{hyperref}
\usepackage{cleveref}
\hypersetup{
  pdftitle={On the structure of minimally K-r-weakly saturated graphs},
  pdfauthor={Oren Dubin and Yuval Peled}
}

\newtheorem{theorem}{Theorem}[section]

\newtheorem{claim}[theorem]{Claim}
\newtheorem{lemma}[theorem]{Lemma}
\newtheorem{proposition}[theorem]{Proposition}

\newtheorem{corollary}[theorem]{Corollary}
\theoremstyle{definition}
\newtheorem{example}[theorem]{Example}

\title{On the structure of minimally $K_r$-weakly saturated graphs}
\author{Oren Dubin \and Yuval Peled\thanks{O.D. and Y.P. were partially supported by the Israel Science Foundation grant ISF-3464/24.}}
\date{}

\begin{document}
\maketitle

\begin{abstract}
The concept of weak saturation was introduced by Bollob\'as in 1968 and has since been studied extensively in both extremal and probabilistic graph theory.
In particular, it is well known that for every $r\ge 4$,
a minimally $K_r$-weakly saturated graph with $n$ vertices has $(r-2)n-\binom{r-1}{2}$ edges.
This work investigates the structure of minimally $K_r$-weakly saturated graphs.

We prove that every minimally $K_r$-weakly saturated graph $G$
on at least $r$ vertices has vertex-connectivity exactly $r-2$.
Moreover, for any separator $S$ of size $r-2$ and any decomposition
of $G$ into two sides along $S$, there is a unique allocation
of the missing edges on $S$ to the two sides such that both
augmented graphs are smaller than $G$ and are minimally $K_r$-weakly saturated. Iterating this decomposition yields a family of $(r-1)$-vertex subsets, which we call the \emph{atoms} of the graph $G$. 

We give several applications of this structural theory. First, writing $d=r-2$, we prove that a minimally $K_r$-weakly saturated graph $G$ is infinitesimally rigid in a realization in $\mathbb R^d$ if and only if the $d+1$ vertices of each of its atoms are affinely independent, thereby strengthening a result of Kalai. Equivalently, we show that the pure condition polynomial of $G$, introduced by White and Whiteley, factors, up to sign, as a product of certain natural determinant polynomials called brackets associated with the atoms of $G$.
Second, using our decomposition, we show that minimally $K_r$-weakly saturated graphs are exponentially rare among all minimally $d$-rigid graphs.
Third, we prove that the $K_r$-bootstrap percolation process starting from any $n$-vertex minimally $K_r$-weakly saturated graph terminates in at most $n-r+1$ rounds, and that this bound is sharp.
\end{abstract}

\section{Introduction}

The concept of weak saturation was introduced by Bollob\'as in his influential paper from 1968~\cite{bollobas1968weakly}. For integers $r\ge3$ and $n\ge r-1$, an $n$-vertex graph $G$ is called \emph{$K_r$-weakly saturated} if the edges of $K_n$ missing from $G$ can be added one at a time until $K_n$ is obtained, with each added edge completing a new copy of $K_r$. 
Bollob\'as determined the weak saturation number, which is the minimum number of edges in such a graph, for $3\le r\le6$. The general formula $(r-2)n-\binom{r-1}{2}$ is implicit in a matroid result of Lov\'asz~\cite{lovasz1977flats} and follows from work of Frankl~\cite{FRANKL1982125}, Kalai~\cite{KALAI1984189,kalai1985hyperconnectivity}, Alon~\cite{alon1985extremal}, and Yu~\cite{YU1993170}.
A $K_r$-weakly saturated graph is called \emph{minimally $K_r$-weakly saturated} if it attains this minimum, and 
the goal of this work is to study the structure of these graphs.

Many fascinating aspects of weak saturation have been studied in both extremal and probabilistic graph theory, including linear-algebraic approaches to minimum percolating sets~\cite{balogh2012linearalgebrabootstrappercolation}, weak saturation for bipartite patterns~\cite{akhmejanova2025weak,bidgoli2018k2tbootstrappercolation,Kronenberg_2021}, weak saturation in random host graphs~\cite{korandi2017saturation}, percolation thresholds~\cite{balogh2012graph,kolesnik2022sharp,bartha2024weakly,bartha2025sharpfusscatalanthresholdsgraph} 
and running times~\cite{bollobas2015maximum,BKPS2026,FMS2026Cycles,FMS2025Accelerating,FMS2025Chains,FMS2026Survey} of graph bootstrap percolation. However, with the exception of $r=3,4$, very little is known about the combinatorial structure of $K_r$-weakly saturated graphs.

For $r=3$, $K_3$-weak saturation is equivalent to graph connectivity, so minimally $K_3$-weakly saturated graphs are spanning trees, one of the most important families of graphs in discrete mathematics and computer science.
For $r=4$, the clique process of Balogh, Bollob\'as, and
Morris~\cite{balogh2012graph} gives a recursive description of
minimally $K_4$-weakly saturated graphs. As observed by
Kolesnik~\cite{kolesnik2022sharp}, every such graph can be built
from single edges by repeatedly taking the union of three graphs.
At each step, each pair of the three graphs meets in exactly one
vertex, and the three intersection vertices are distinct.
In this work, we discover a new decomposition for minimally $K_r$-weakly saturated graphs for all $r\ge 4$, and find interesting applications for this decomposition in both rigidity theory and asymptotic enumeration of these graphs.

Let $G=(V,E)$ be a graph. A vertex subset $S\subseteq V(G)$ is called a \emph{separator} if $G-S$ is disconnected. For a noncomplete graph, its vertex-connectivity is the minimum size of a separator.
Every separator $S$ in a $K_r$-weakly saturated graph has size at least $r-2$. Indeed, the first edge added between distinct components of $G-S$ must complete a copy of $K_r$ whose other $r-2$ vertices all lie in $S$.
We observe that for a minimally $K_r$-weakly saturated graph $G$, this lower bound on the vertex connectivity of $G$ is attained. This crucial observation follows directly from results of Kalai~\cite{KALAI1984189} and Alfakih~\cite{alfakih2017graph}. 

\begin{proposition}\label{prop: connectivity}
    Let $r\ge 4$ be an integer and $G$ be a minimally $K_r$-weakly saturated graph on at least $r$ vertices. Then the vertex-connectivity of $G$ is $r-2$.
\end{proposition}

Next, we prove that a minimally $K_r$-weakly saturated graph admits a natural decomposition at any separator $S$ of size $r-2$.
For any graph $G=(V,E)$ and any separator $S$ of $G$, an \emph{$S$-decomposition} of $G$ consists of two vertex subsets $U_1,U_2\subseteq V$ such that
\(
U_1\cup U_2=V,~ U_1\cap U_2=S,
\)
both $U_1\setminus S$ and $U_2\setminus S$ are nonempty, and there is no edge between them.

\begin{theorem}\label{thm: decomposition}
Let $r\ge 4$ be an integer,
$G=(V,E)$ be a minimally $K_r$-weakly saturated graph on at least $r$ vertices,
$S$ be a separator of $G$ of size $r-2$, and $U_1,U_2$ be an $S$-decomposition of $G$. Then there exists a unique partition of the missing edges of $S$,
\[
\binom{S}{2}\setminus E(G[S])=F_1\mathbin{\dot\cup}F_2
\]
such that, for each $i=1,2$, the graph $G[U_i]+F_i$ is minimally $K_r$-weakly saturated on the vertex set $U_i$.
\end{theorem}
Here we use the convention that $K_{r-1}$ is minimally $K_r$-weakly saturated. The decomposition also strengthens Proposition~\ref{prop: connectivity} by showing that a minimally $K_r$-weakly saturated graph contains no $(r-1)$-connected subgraph (Corollary~\ref{cor:no-connected-subgraph}).

\medskip

Starting from a minimally $K_r$-weakly saturated graph $G$, we can apply Theorem \ref{thm: decomposition} repeatedly to obtain smaller minimally $K_r$-weakly saturated graphs until every remaining graph is a copy of $K_{r-1}$. 
We call the vertex sets of these terminal graphs the \emph{atoms} of $G$ and denote their family by $\mathcal A(G)\subseteq\binom{V(G)}{r-1}$.
Although the recursive decomposition may depend on the choices of separators and sides, the following theorem shows that the resulting family of atoms is independent of these choices and uniquely determines $G$.

\begin{theorem}\label{thm: atoms}
Fix $r\ge 4$ and let $G$ be a minimally $K_r$-weakly
saturated graph on $n\ge r-1$ vertices.
Then $\mathcal A(G)$ is independent of the choices made
throughout the decomposition. The family $\mathcal A(G)$ consists of
$n-r+2$ atoms, each occurring exactly once in every
decomposition, and every vertex $v\in V(G)$ belongs to exactly $\deg_G(v)-r+3$ atoms. 
Moreover, the map
$G\mapsto\mathcal A(G)$ is injective.
\end{theorem}

We now turn to several applications of this decomposition, mostly related to rigidity-theoretic aspects of minimally $K_r$-weakly saturated graphs. 
Let us first recall some basic definitions and results from rigidity theory, which we will need in the sequel. For a more detailed introduction to rigidity theory, we refer the reader to~\cite{connelly2005generic,graver1993combinatorial}.
Throughout this work, we set $d=r-2$ and use whichever
parameter is more convenient.
A framework in $\mathbb R^d$ consists of a graph $G=(V,E)$
and a realization $p:V\to\mathbb R^d$.
The rigidity matrix $R(G,p)$ of the framework is the
$|E|\times d|V|$ matrix given by the differential at $p$
of the map
\[
    p\mapsto \frac12\bigl(\|p(u)-p(v)\|^2\bigr)_{uv\in E}.
\]
For $|V|\ge d+1$, the framework is called
\emph{infinitesimally rigid} if its rigidity matrix has rank
$d|V|-\binom{d+1}{2}$.
For a generic realization, whose coordinates
are algebraically independent over $\mathbb Q$,
the infinitesimal translations and rotations span a
$\binom{d+1}{2}$-dimensional subspace of the kernel,
called the space of trivial infinitesimal motions.
Since the rank at any realization is at most the generic rank,
the rigidity matrix $R(G,p)$ has rank at most $d|V|-\binom{d+1}{2}$
for every realization $p$.
A graph is called \emph{$d$-rigid} if its generic realizations in $\mathbb R^d$ are infinitesimally rigid, and \emph{minimally $d$-rigid} if, in addition, it has exactly $d|V|-\binom{d+1}{2}$ edges.

Kalai~\cite{KALAI1984189} connected weak saturation and rigidity by showing that every general-position realization of a $K_r$-weakly saturated graph in $\mathbb R^{r-2}$ is infinitesimally rigid. In particular, for $d=r-2$, every such graph on $n$ vertices is $d$-rigid and therefore has at least $dn-\binom{d+1}{2}$ edges. This gives a rigidity-theoretic proof of Bollob\'as' conjecture.

A generically infinitesimally rigid graph may nevertheless have realizations that are not infinitesimally rigid. For a minimally $d$-rigid graph $G$, White and Whiteley~\cite{white1983algebraic} proved that these exceptional realizations are precisely the zero set of a polynomial of degree $d(n-d)$ in the vertex coordinates, called the \emph{pure condition polynomial} of $G$ and denoted by $P_G$. This polynomial is defined up to an overall sign.

Our next result gives a geometric interpretation of the atoms of a minimally $K_r$-weakly saturated graph $G$. For a vertex set $A=\{v_1<\ldots<v_{d+1}\}$, the \emph{bracket} $[A]$ is the polynomial of degree $d$ in the vertex coordinates whose value at a realization $p$ is the determinant of the matrix with columns $(p(v_1),1),\ldots,(p(v_{d+1}),1)$. Thus $[A](p)=0$ precisely when $p(v_1),\ldots,p(v_{d+1})$ are affinely dependent. 
Kalai's proof implies that $P_G(p)\ne 0$ for every general-position realization $p$ of $G$ in $\mathbb C^d$. Together with the irreducibility of the brackets, this yields an algebraic proof that $P_G$ factors, up to a nonzero scalar, into a product of $n-d$ brackets. We give a combinatorial proof of this factorization and show that its factors are precisely the brackets of the atoms of $G$. The assertion in Theorem~\ref{thm: atoms} that the atoms of $G$ are independent of the decomposition choices follows from this factorization and the uniqueness of factorization into irreducibles.

\begin{theorem}\label{thm: PC}
Let $r\ge4$ and let $G$ be a minimally $K_r$-weakly saturated graph on at least $r-1$ vertices. Then the pure condition polynomial of $G$ is
\[
P_G=\pm\prod_{A\in\mathcal A(G)}[A].
\]
\end{theorem}
In other words, a realization of $G$ fails to be infinitesimally rigid if and only if the vertices of at least one of its atoms are affinely dependent.

The following question arose in discussions with Kalai~\cite{kalai-private} and it concerns the converse of his result:
Does infinitesimal rigidity in every general-position realization imply weak saturation?
Without minimality, the converse fails even in the plane (see Example~\ref{ex:planar-converse}). However, for minimally $2$-rigid graphs we show that the converse does hold.
\begin{theorem}\label{thm: converse}
    Let $G$ be a minimally $2$-rigid graph. Then $G$ is $K_4$-weakly saturated if and only if every general-position realization of $G$ in $\mathbb R^2$ is infinitesimally rigid.
\end{theorem}
We conjecture that for every $d\ge3$, a minimally $d$-rigid graph on at least $d+1$ vertices is $K_{d+2}$-weakly saturated whenever every general-position realization in $\mathbb R^d$ is infinitesimally rigid.

Our next result is enumerative. It is natural to expect that $K_r$-weak saturation is a very restrictive way for a graph to be $d$-rigid, and thus that most minimally $d$-rigid graphs are not $K_r$-weakly saturated. Combining our decomposition with results of Gruda and the second author~\cite{GrudaPeled}, we prove that the proportion of minimally weakly saturated graphs among minimally $d$-rigid graphs is, in fact, exponentially small.

\begin{theorem}\label{thm: enumeration}
Fix $r\ge4$ and set $d=r-2$. Let $G$ be chosen uniformly from the minimally $d$-rigid graphs on the labelled vertex set $[n]$. Then there exists a constant $\rho=\rho(r)>0$ such that for all sufficiently large $n$,
\[
\Pr\bigl(G\text{ is }K_r\text{-weakly saturated }\bigr)
\le e^{-\rho n}.
\]
\end{theorem}

Finally, we study the running time of the $K_r$-bootstrap
percolation process starting from a minimally $K_r$-weakly
saturated graph. The process is carried out in rounds, where
in each round all missing edges whose addition completes
a copy of $K_r$ are added simultaneously.
There is a beautiful body of work on slow bootstrap
percolation, concerning the maximum number of rounds before
the process stabilizes (see~\cite{FMS2026Survey} for a survey).
While for $r=4$ the maximum running time is
$n-3$~\cite{bollobas2015maximum}, surprisingly, for every $r\ge6$
it is of order $\Theta(n^2)$, and already for $r=5$
it can be as large as $n^{2-o(1)}$~\cite{BKPS2026}.
Such slow behavior is possible even when the starting graph
is required to percolate~\cite{FMS2026Survey}.
The constructions exhibiting these superlinear running
times, however, use graphs with far more edges than the
weak saturation number. This raises a natural question:
how slowly can a minimally $K_r$-weakly saturated graph
percolate?

It is easy to see that $n-r+1$ rounds may be necessary.
Indeed, starting from $K_r$ minus an edge, one can
iteratively add a vertex of degree $r-2$ whose neighborhood
contains both endpoints of an edge added in the last round
of the preceding process. Each such extension preserves
minimal weak saturation and increases the running time
by one. Our next result shows that $n-r+1$ rounds are
always sufficient.

\begin{theorem}\label{thm: percolation time}
For every $r\ge4$ and $n\ge r-1$, the $K_r$-bootstrap
percolation process starting from any $n$-vertex minimally
$K_r$-weakly saturated graph terminates in at most
$n-r+1$ rounds.
\end{theorem}

The key mechanism underlying the $n-3$ bound for
$K_4$-bootstrap percolation is the merging of cliques,
as captured by the clique process of Balogh, Bollobás
and Morris~\cite{balogh2012graph}. Hence, Theorem~\ref{thm: percolation time} illustrates how our decomposition theorem extends the same structural picture to minimally $K_r$-weakly saturated graphs for arbitrary $r$.

The remainder of the paper is organized as follows.
Section~\ref{sec:preliminaries} reviews rigidity of frameworks and the pure condition polynomial.
In Section~\ref{sec:decomposition}, we decompose minimally $K_r$-weakly saturated graphs along minimum separators and show how to recover a graph from its atoms.
In Section~\ref{sec:pure-condition}, we factor the pure condition polynomial into the brackets of the atoms and prove the converse to Kalai's theorem for minimally $2$-rigid graphs.
Section~\ref{sec:counting} counts atom families to prove Theorem~\ref{thm: enumeration}.
Finally, in Section~\ref{sec:percolation-time}, we establish a sharp upper bound on the running time of the $K_r$-bootstrap percolation process starting from a minimally $K_r$-weakly saturated graph.

\section{Preliminaries}\label{sec:preliminaries}

\subsection{Rigidity of frameworks}

Let $G=(V,E)$ be a graph. A realization $p\colon V\to\mathbb R^d$ is \emph{generic} if its coordinates are algebraically independent over $\mathbb Q$. It is in \emph{general position} if the images of every set of at most $d+1$ vertices are affinely independent.

The rigidity matrix $R(G,p)$ of a framework $(G,p)$ has one row for each edge and a block of
$d$ columns for each vertex. For an edge $vw$ and a vertex $x$, the corresponding row block is
\[
    R(G,p)_{vw,x}=
    \begin{cases}
        (p(v)-p(w))^{\mathsf T} & \text{if } x=v,\\
        (p(w)-p(v))^{\mathsf T} & \text{if } x=w,\\
        0 & \text{otherwise}.
    \end{cases}
\]
An \emph{infinitesimal motion} of $(G,p)$ is an assignment of velocities $u\colon V\to\mathbb R^d$
satisfying $R(G,p)u=0$, or equivalently,
\[
    \langle p(v)-p(w),u(v)-u(w)\rangle=0 \qquad (vw\in E(G)).
\]
The \emph{trivial} infinitesimal motions are those of the form $u(v)=a+Ap(v)$, where $a\in\mathbb R^d$
and $A$ is skew-symmetric.
As mentioned above, Kalai proved the following connection between rigidity and weak saturation.
\begin{theorem}[Kalai~\cite{KALAI1984189}]\label{thm:kalai-rigidity}
Let $G$ be a $K_{d+2}$-weakly saturated graph on at least $d+1$ vertices. Then every general-position realization of $G$ in $\mathbb R^d$ is infinitesimally rigid.
\end{theorem}

Our work requires studying the rigidity of weakly saturated graphs in greater depth via the notions of global and universal rigidity.
A framework $(G,p)$ is \emph{globally rigid} in $\mathbb R^d$ if every realization of $G$ in $\mathbb R^d$
with the same edge lengths as $p$ has the same distances between all pairs of vertices.
It is \emph{universally rigid} if this holds for realizations in every $\mathbb R^D$ with $D\ge d$.
A graph is \emph{generically globally rigid} in $\mathbb R^d$ if each of its generic realizations there
is globally rigid. 

The following three results are used to prove Proposition \ref{prop: connectivity}.

\begin{theorem}[Alfakih~\cite{alfakih2017graph}]\label{thm:alfakih}
Every $(d+1)$-connected graph on at least $d+2$ vertices admits a general-position realization in $\mathbb R^d$ that is universally rigid.
\end{theorem}

\begin{theorem}[Connelly and Whiteley~\cite{connellywhiteley2010coning}]\label{thm:connelly-whiteley}
If $G$ has a realization in $\mathbb R^d$ that is both infinitesimally rigid and globally rigid, then $G$ is generically globally rigid in $\mathbb R^d$.
\end{theorem}

\begin{theorem}[Hendrickson~\cite{hendrickson1992conditions}]\label{thm:hendrickson}
Let $G$ be a generically globally rigid graph in $\mathbb R^d$ on at least $d+2$ vertices. Then $G$ is $(d+1)$-connected and $G-e$ is $d$-rigid for every edge $e$ of $G$.
\end{theorem}

\subsection{The pure condition polynomial}

Suppose that $G$ has $n\ge d+1$ vertices and $dn-\binom{d+1}{2}$ edges.
To obtain a square matrix from $R(G,p)$, choose an ordered tuple of
distinct vertices $v_1,\ldots,v_d$ of $G$, called the \emph{anchor vertices}.
For each $i=1,\ldots,d$, attach $d-i+1$ bars from $v_i$ to fixed
auxiliary points $x_{ij}\in\mathbb R^d$, $1\le j\le d-i+1$.
These bars define a \emph{tie-down} matrix $T$ with
$\binom{d+1}{2}$ rows: the row corresponding to the bar from $v_i$
to $x_{ij}$ has $(p(v_i)-x_{ij})^{\mathsf T}$ in the block
corresponding to $v_i$ and zeros elsewhere.
Appending the rows of $T$ to those of $R(G,p)$ gives the square
matrix $R(G,p;T)$.

With the vertex and auxiliary coordinates treated as indeterminates,
White and Whiteley's factorization~\cite[Theorem~3.13 and Lemma~4.1]{white1983algebraic}
gives, up to sign,
\[
    \det R(G,p;T)=Q_T(p,x)\,P_G(p),
\]
where $P_G$, called the \emph{pure condition} of $G$, is a polynomial
in the vertex coordinates that is independent, up to sign, of the
choice of tie-down.
The factor $Q_T$ depends only on the anchor positions
$p(v_1),\ldots,p(v_d)$ and the auxiliary points $x_{ij}$.
We normalize it by setting
\[
    Q_T(p,x)=\det R(K_d,p;T),
\]
where $K_d$ is the complete graph on the anchor vertices,
with the same tie-down.
If the anchor positions are affinely independent, then
$Q_T(p,x)\ne0$ for a generic choice of the auxiliary points.

For a minimally $d$-rigid graph $G$ on at least $d+1$ vertices,
$P_G(p)$ vanishes precisely when the rows of $R(G,p)$ are dependent,
or equivalently, when $(G,p)$ is not infinitesimally rigid.
If $G$ has the prescribed edge count but is generically dependent,
we set $P_G\equiv0$.
With the above normalization, we take $P_{K_d}\equiv1$, while
White and Whiteley~\cite[Corollary~4.2]{white1983algebraic} give
\[
    P_{K_{d+1}}=\pm[V(K_{d+1})].
\]

\section{Decomposition along minimum separators}\label{sec:decomposition}

\subsection{Vertex connectivity}

We first prove Proposition~\ref{prop: connectivity}. The upper bound on connectivity comes from the following rigidity lemma, which we will also use in Section~\ref{sec:pure-condition}.

\begin{lemma}\label{lem:connectivity}
Let $G$ be a minimally $d$-rigid graph on at least $d+2$ vertices.
If every general-position realization of $G$ in $\mathbb R^d$ is infinitesimally rigid, then $G$ has a separator of size at most $d$.
\end{lemma}

\begin{proof}
Suppose, for a contradiction, that $G$ is $(d+1)$-connected.
By Theorem~\ref{thm:alfakih}, $G$ has a universally rigid general-position realization in $\mathbb R^d$.
This realization is globally rigid and, by our hypothesis on $G$, is also infinitesimally rigid.
Theorem~\ref{thm:connelly-whiteley} now implies that $G$ is generically globally rigid in $\mathbb R^d$.
Since $|V(G)|\ge d+2$, Theorem~\ref{thm:hendrickson} implies that
deleting any edge of $G$ leaves a $d$-rigid graph, contradicting minimality.
\end{proof}

Recall that throughout this work $r=d+2$.

\begin{proof}[Proof of Proposition~\ref{prop: connectivity}]
Fix a \emph{percolation sequence} for $G$, that is, an ordering of its missing edges in which each edge, when added, completes a copy of $K_r$. We call any such copy a \emph{witness} for that step.
Let $S$ be a separator and partition $V(G)\setminus S$ into two nonempty sets with no edge between them.
Consider the first edge added between these sets. The other $r-2$ vertices of its witness must all lie in $S$, since each is adjacent to both endpoints.
Hence $|S|\ge d$. This argument applies to every $K_r$-weakly saturated graph.
By Theorem~\ref{thm:kalai-rigidity}, every general-position realization of $G$ in $\mathbb R^d$ is infinitesimally rigid, and since
$G$ has exactly $d|V(G)|-\binom{d+1}{2}$ edges, it is minimally $d$-rigid.
Lemma~\ref{lem:connectivity} therefore gives a separator $S$ of size at most $d$, concluding the proof.
\end{proof}

The same argument gives a characterization of generic global rigidity within the larger class of $K_r$-weakly saturated graphs.

\begin{corollary}
Fix $r=d+2\ge 4$. Let $G$ be a $K_r$-weakly saturated graph on at least $r$ vertices.
Then $G$ is generically globally rigid in $\mathbb R^d$ if and only if it is $(d+1)$-connected.
\end{corollary}

\begin{proof}
First, it is clear that every generically globally rigid graph in $\mathbb R^d$ with at least $d+2$ vertices is $(d+1)$-connected. Indeed, otherwise there is a hyperplane containing the separator and
reflecting one side across it violates global rigidity.
For the converse, if $G$ is $(d+1)$-connected, then the general-position realization given by Theorem~\ref{thm:alfakih} is globally rigid and, by Theorem~\ref{thm:kalai-rigidity}, infinitesimally rigid.
Theorem~\ref{thm:connelly-whiteley} gives generic global rigidity.
\end{proof}

\subsection{Decomposition at a fixed separator}

Let $G$ be a minimally $K_r$-weakly saturated graph and let $S$ be a separator of size $d$.
Fix an $S$-decomposition with sides $U_1,U_2$, and write $V_i=U_i\setminus S$ for $i=1,2$.
Thus $V_1$ and $V_2$ are nonempty, and no edge of $G$ joins them.





\begin{lemma}\label{lem: full clique}
Let $K_S$ denote the complete graph on $S$. For each $i=1,2$, the graph $G[U_i]+K_S$ is $K_r$-weakly saturated on $U_i$.
\end{lemma}

\begin{proof}
Denote by $\langle F\rangle_{K_r}$ the closure of a graph $F$ under $K_r$-percolation, obtained by adding edges that complete copies of $K_r$ until no further edge can be added.
By symmetry, it suffices to show that $H=\langle G[U_1]+K_S\rangle_{K_r}$ is complete. Choose a maximal clique $C$ of $H$ containing $S$.
Every vertex outside $C$ has fewer than $d$ neighbors in $C$, since $d$ such neighbors would witness every missing edge from that vertex to $C$.

We claim that $\langle G\rangle_{K_r}\subseteq J:=H\cup K_{C\cup V_2}$.
Indeed, $J$ contains $G$, so if the claim fails, we may take the first edge $e$ outside $J$ in a percolation sequence starting from $G$, and let $W$ be its witness. By the choice of $e$, every edge of $W-e$ lies in $J$.
The witness $W$ cannot lie entirely in $U_1$, since $J[U_1]=H$ is closed under $K_r$-percolation, or entirely in $C\cup V_2$, since this set spans a clique in $J$.
Thus $W$ meets both $U_1\setminus C$ and $V_2$. As $J$ has no edge between these sets, $e$ must join them and the other $d$ vertices of $W$ must all lie in $C$. This gives the endpoint in $U_1\setminus C$ at least $d$ neighbors in $C$, a contradiction.
Since $G$ is weakly saturated, $\langle G\rangle_{K_r}=K_{V(G)}$. Hence $J$ is complete, and so is $H=J[U_1]$.
\end{proof}

We now prove Theorem~\ref{thm: decomposition} in a stronger form that will be used in the factorization of the pure condition.

\begin{lemma}\label{lem: unique decomposition}
Suppose $G$ is minimally $K_r$-weakly saturated.
For the fixed $S$-decomposition $U_1,U_2$, there is a unique partition $F_1,F_2$ of the missing edges on $S$
for which both graphs $G_i=G[U_i]+F_i$ are $d$-rigid.
For this partition, both graphs are minimally $K_r$-weakly saturated.
\end{lemma}

\begin{proof}
Put $c=\binom{d+1}{2}$. For any partition of the missing edges on $S$, the total number of edges in the two augmented sides is
\begin{equation}\label{eq:separator-edge-count}
 |E(G_1)|+|E(G_2)|=|E(G)|+\binom d2=(d|U_1|-c)+(d|U_2|-c),
\end{equation}
since $|S|=d$ and $|E(G)|=d|V(G)|-c$. Thus if both sides are $d$-rigid, each has exactly $d|U_i|-c$ edges and its rigidity rows are independent at a generic realization.

Fix a percolation sequence for $G$, and choose a witness for each edge added.
The first edge between $V_1$ and $V_2$ has a witness whose other $d$ vertices are exactly $S$. Thus $S$ is already complete when this edge is added, so
before it becomes complete, every witness lies entirely on one side.
We can therefore determine the assignment of each missing edge on $S$ during the run of the percolation: 

\begin{center}
Place a missing edge on $S$ in $F_i$ 
if 
its witness in the percolation for $G$ lies in $U_{3-i}$.
\end{center}

To see that $G_i=G[U_i]+F_i$ percolates, we first show that $F_{3-i}\subseteq\langle G_i\rangle_{K_r}$. Indeed, suppose for a contradiction that $e$ is the first edge added to $F_{3-i}$ in the run of the percolation that does not belong to $\langle G_i\rangle_{K_r}$. At the moment $e$ is added to $F_{3-i}$, its witness lies entirely in $U_i$. By the choice of $e$, every previously
added edge on $S$ belongs to $\langle G_i\rangle_{K_r}$: it is
either in $F_i$ or is an earlier member of $F_{3-i}$.
Replaying the preceding additions in the percolation process of $G$ within $U_i$ therefore shows
that all the other edges of this witness belong to
$\langle G_i\rangle_{K_r}$.
Hence $e\in\langle G_i\rangle_{K_r}$, a contradiction.
This implies that $G[U_i]+K_S$ is a subgraph of $\langle G_i\rangle_{K_r}$ and hence $G_i$ percolates by Lemma~\ref{lem: full clique}. 

Since each $G_i$ is weakly saturated, it has at least $d|U_i|-c$
edges, and hence by~\eqref{eq:separator-edge-count} both sides
attain their minimum. In particular, both are minimally $d$-rigid
by Kalai's theorem.
To prove uniqueness, note that the argument above in fact shows that
every edge $e\in F_{3-i}$ belongs to the $K_r$-closure of
$G[U_i]$ augmented by only those edges of $F_i$ that precede $e$
in the percolation sequence.
Suppose that another partition $F'_1,F'_2$ makes both sides
$d$-rigid, and let $e$ be the first separator edge whose assignment
differs. By symmetry, assume that $e\in F_1\cap F'_2$.
Since all earlier assignments agree, the above observation gives
\[
    e\in\langle (G[U_2]+F'_2)-e\rangle_{K_r}.
\]
By Theorem~\ref{thm:kalai-rigidity}, adding an edge along a
$K_r$-percolation sequence preserves the row span of the rigidity
matrix under a generic realization.
Consequently, the rigidity row of $e$ lies in the span of the
other rows of the rigidity matrix of $G[U_2]+F'_2$,
contradicting its minimal $d$-rigidity, which follows
from~\eqref{eq:separator-edge-count}.
\end{proof}

We call $G_1,G_2$ the \emph{augmented sides} of the decomposition.
One consequence of Theorem~\ref{thm: decomposition} is that the connectivity bound extends to all subgraphs.

\begin{corollary}\label{cor:no-connected-subgraph}
A minimally $K_r$-weakly saturated graph contains no $(d+1)$-connected subgraph.
\end{corollary}

\begin{proof}
We induct on the number of vertices, starting with $K_{d+1}$.
For a larger graph, take a separator $S$ of size $d$.
A subgraph meeting both $V_1$ and $V_2$ is disconnected by deleting its vertices in $S$.
Every other subgraph is also a subgraph of one of the two augmented sides, to which the induction hypothesis applies.
\end{proof}

\subsection{Recursive decomposition}

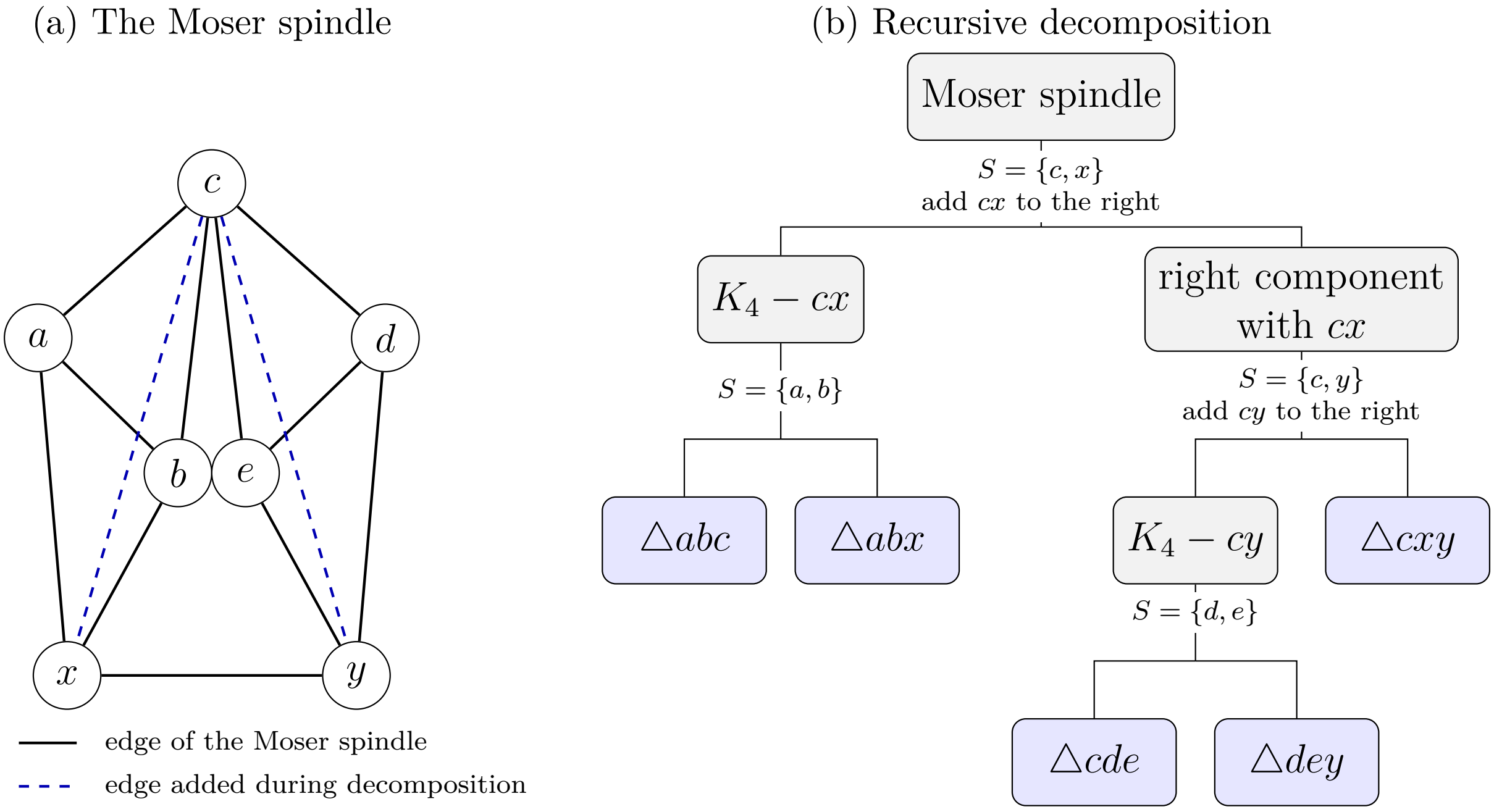
\begin{figure}
    \centering
    \resizebox{\textwidth}{!}{%
    \begin{tikzpicture}[
        vertex/.style={
            circle,
            draw,
            fill=white,
            minimum size=7mm,
            inner sep=0pt
        },
        component/.style={
            draw,
            rounded corners,
            fill=gray!10,
            minimum width=17mm,
            minimum height=9mm,
            align=center
        },
        atom/.style={
            component,
            fill=blue!10
        },
        separator/.style={
            font=\scriptsize,
            fill=white,
            inner sep=2pt,
            align=center
        },
        original/.style={
            thick
        },
        added/.style={
            thick,
            dashed,
            blue!70!black
        }
    ]


    \begin{scope}[xshift=-4.8cm]
        \node[font=\small] at (0,5.45)
            {(a) The Moser spindle};

        \node[vertex] (c) at (0,3.8) {$c$};

        \node[vertex] (a) at (-1.8,2.2) {$a$};
        \node[vertex] (b) at (-0.35,0.8) {$b$};
        \node[vertex] (x) at (-1.5,-1.3) {$x$};

        \node[vertex] (d) at (1.8,2.2) {$d$};
        \node[vertex] (e) at (0.35,0.8) {$e$};
        \node[vertex] (y) at (1.5,-1.3) {$y$};

        \draw[original]
            (c)--(a)--(x)--(b)--(c)
            (a)--(b);

        \draw[original]
            (c)--(d)--(y)--(e)--(c)
            (d)--(e);

        \draw[original] (x)--(y);

        \draw[added] (c)--(x);
        \draw[added] (c)--(y);

        \draw[original] (-2,-2)--(-1.4,-2);
        \node[anchor=west,font=\scriptsize] at (-1.25,-2)
            {edge of the Moser spindle};

        \draw[added] (-2,-2.45)--(-1.4,-2.45);
        \node[anchor=west,font=\scriptsize] at (-1.25,-2.45)
            {edge added during decomposition};
    \end{scope}


    \begin{scope}[xshift=3.8cm]
        \node[font=\small] at (0,5.45)
            {(b) Recursive decomposition};

        \node[component] (M) at (0,4.7)
            {Moser spindle};

        \node[component] (L) at (-2.7,2.6)
            {$K_4-cx$};

        \node[component,minimum width=32mm] (R) at (2.7,2.6)
            {right component\\with $cx$};

        \coordinate (B1) at (0,3.35);

        \draw (M)--(B1);
        \draw (B1)-|(L);
        \draw (B1)-|(R);

        \node[separator] at (0,3.77)
            {$S=\{c,x\}$\\add $cx$ to the right};

        \node[atom] (A1) at (-3.7,0.1)
            {$\triangle abc$};

        \node[atom] (A2) at (-1.7,0.1)
            {$\triangle abx$};

        \coordinate (B2) at (-2.7,1.15);

        \draw (L)--(B2);
        \draw (B2)-|(A1);
        \draw (B2)-|(A2);

        \node[separator] at (-2.7,1.65)
            {$S=\{a,b\}$};

        \node[component] (Q) at (1.6,0.1)
            {$K_4-cy$};

        \node[atom] (A5) at (3.8,0.1)
            {$\triangle cxy$};

        \coordinate (B3) at (2.7,1.15);

        \draw (R)--(B3);
        \draw (B3)-|(Q);
        \draw (B3)-|(A5);

        \node[separator] at (2.7,1.6)
            {$S=\{c,y\}$\\add $cy$ to the right};

        \node[atom] (A3) at (0.55,-2.2)
            {$\triangle cde$};

        \node[atom] (A4) at (2.65,-2.2)
            {$\triangle dey$};

        \coordinate (B4) at (1.6,-1.15);

        \draw (Q)--(B4);
        \draw (B4)-|(A3);
        \draw (B4)-|(A4);

        \node[separator] at (1.6,-0.65)
            {$S=\{d,e\}$};
    \end{scope}

    \end{tikzpicture}%
    }

    \caption{A decomposition of the Moser spindle into the five atoms $abc$, $abx$, $cde$, $dey$, and $cxy$. The dashed edges $cx$ and $cy$ are added on the indicated sides during the decomposition.}
    \label{fig:moser-spindle-atoms}
\end{figure}

Starting with a minimally $K_r$-weakly saturated graph $G$ on $n\ge d+1$ vertices, apply Theorem~\ref{thm:
decomposition} to each piece with at least $d+2$ vertices.
Each step gives two smaller graphs, and the only possible terminal graph is $K_{d+1}$.
A choice of steps gives a rooted binary tree $\mathcal T$ with $G$ at its root and the augmented sides of each decomposition as its children.
We call the vertex sets of the leaves of $\mathcal T$ the \emph{atoms} of the decomposition, and denote the family of all atoms by $\mathcal A_{\mathcal T}(G)$. In the next section we show that this family is independent of the choices made in the decomposition, and hence we may write $\mathcal A(G)$ for the atoms of $G$.
Figure~\ref{fig:moser-spindle-atoms} illustrates this construction for the Moser spindle.

\begin{lemma}\label{lem:decomposition-leaves}
Every decomposition tree of $G$ has $n-d$ leaves with pairwise distinct vertex sets.
Each vertex $v$ belongs to exactly $\deg_G(v)-d+1$ leaves.
\end{lemma}

\begin{proof}
We induct on $n$. If $G=K_{d+1}$, the root is the only leaf and every vertex has degree $d$.
Otherwise, let $G_1,G_2$ be the augmented sides of the first split, with vertex sets $U_1,U_2$ and separator $S=U_1\cap U_2$. By induction the two branches contribute
\[
 (|U_1|-d)+(|U_2|-d)=n-d
\]
leaves. Within each branch their vertex sets are distinct, and a $(d+1)$-set cannot occur in both branches because $|U_1\cap U_2|=d$.

If $v\notin S$, all leaves containing $v$ lie in the branch of the unique child containing $v$, and its degree in that child is $\deg_G(v)$. The formula follows by induction.
Now let $v\in S$. Each neighbor of $v$ outside $S$ contributes once to $\deg_{G_1}(v)+\deg_{G_2}(v)$.
For each $u\in S\setminus\{v\}$, the edge $uv$ occurs in both children if it belongs to $G$ and in exactly one child otherwise. Thus
$\deg_{G_1}(v)+\deg_{G_2}(v)=\deg_G(v)+d-1$.
By induction the number of leaves containing $v$ is
\[
 (\deg_{G_1}(v)-d+1)+(\deg_{G_2}(v)-d+1)=\deg_G(v)-d+1\,.
\]
\end{proof}

Can two distinct minimally $K_r$-weakly saturated graphs on the same
vertex set have the same set of atoms? The following theorem shows
that the answer is no.

\begin{theorem}\label{thm:atom-reconstruction}
Let $G$ be a minimally $K_r$-weakly saturated graph and let
$\mathcal T$ be a decomposition tree of $G$. Then $G$ is uniquely
determined by the family $\mathcal A_{\mathcal T}(G)$ of vertex sets
of its leaves.
\end{theorem}

We give two proofs. The first uses the fact, proved in
Section~\ref{sec:pure-condition}, that $\mathcal A_{\mathcal T}(G)$
is independent of $\mathcal T$. There we deduce this independence
from the factorization of the pure condition of $G$ into brackets,
without using the reconstruction theorem. The second proof is purely
combinatorial.

\begin{proof}[First proof]
Write $\mathcal A=\mathcal A_{\mathcal T}(G)$. We reconstruct $G$
by induction on $|\mathcal A|$. If $\mathcal A$ consists of a single
atom, then $G$ is the complete graph on that atom.

Otherwise, choose a partition of $\mathcal A$ into two nonempty
subfamilies $\mathcal A_1,\mathcal A_2$ such that the sets
\(
    U_i=\bigcup_{A\in\mathcal A_i} A,~i=1,2,
\)
satisfy $|U_1\cap U_2|=d$. Such a partition exists by taking $\mathcal A_1$ and $\mathcal A_2$ to be
the atom families of the two branches at the root of $\mathcal T$.

Set $S=U_1\cap U_2$. We claim that $S$ is a separator of $G$.
Indeed, the leaves cover $V(G)$, so $U_1\cup U_2=V(G)$. Each $U_i$
contains an atom of size $d+1$, whereas $|S|=d$, so both
$U_1\setminus S$ and $U_2\setminus S$ are nonempty. Every edge
of $G$ occurs in some leaf, since at each split it is retained in
at least one child. Its endpoints therefore lie together in an atom
and hence together in $U_1$ or in $U_2$. Thus no edge of $G$ joins
$U_1\setminus S$ to $U_2\setminus S$, proving the claim.

We may therefore start a decomposition of $G$ at the separator $S$
with sides $U_1,U_2$. Let $G_1,G_2$ be the augmented sides given
by Theorem~\ref{thm: decomposition}, and extend this split to a
decomposition tree of $G$. By independence of the atom family (see Section~\ref{sec:pure-condition}),
the new tree also has atom family $\mathcal A$. Each atom has
$d+1$ vertices and $|U_1\cap U_2|=d$, so no atom is contained in
both sides. Thus the leaves below $G_i$ have precisely the vertex
sets in $\mathcal A_i$. By induction, $\mathcal A_i$ determines $G_i$
for each $i$.

To recover $G$ from $G_1\cup G_2$, delete every edge on $S$ that
occurs in exactly one child. Indeed, each original edge on $S$
occurs in both children, and each missing edge on $S$ was added
to exactly one child.
\end{proof}

We now turn to the purely combinatorial proof. We will characterize
the nonedges of $G$ directly in terms of its atoms in some decomposition.
We first show how to recognize a nonedge when the decomposition tree is given.

\begin{claim}\label{claim: non_edge_criterion}
Let $G$ be a minimally $K_r$-weakly saturated graph and let
$\mathcal T$ be a decomposition tree of $G$.
For any two distinct vertices $u,v\in V(G)$, we have
$uv\notin E(G)$ if and only if there exist two siblings $H_1,H_2$
in $\mathcal T$ such that
\begin{equation}\label{eq:non_edge_criterion}
    u\in V(H_1)\setminus V(H_2)
    \quad\text{and}\quad
    v\in V(H_2)\setminus V(H_1).
\end{equation}
\end{claim}
\begin{proof}
First, suppose that two siblings $H_1,H_2$ in $\mathcal T$ satisfy
condition~\eqref{eq:non_edge_criterion}, and let $H$ be their parent.
Then $u$ and $v$ lie on opposite sides of the separator in the
decomposition of $H$, so $uv\notin E(H)$.
Since each augmented side of a split contains the subgraph of its
parent induced by its vertex set, every node of $\mathcal T$
contains all the edges of $G$ on its vertex set.
We conclude that $uv\notin E(G)$.

Conversely, suppose that $uv\notin E(G)$.
We proceed by induction on $|V(G)|$.
If $|V(G)|=d+1$, then $G$ is complete and the claim is vacuous.
Otherwise, let $G_1,G_2$ be the two children of the root, and let
$S=V(G_1)\cap V(G_2)$ be the corresponding separator.
If $u$ and $v$ lie on opposite sides of $S$, we are done.
Otherwise, we claim that at least one child contains both vertices
but not the edge $uv$.
Indeed, if exactly one child contains both vertices, then $uv$
is missing in that child, since only edges on $S$ are added
in the decomposition.
If both children contain both vertices, then $u,v\in S$,
and $uv$ is allocated to exactly one child and hence is missing
in the other.
In either case, the claim follows by applying the induction
hypothesis to a child containing the vertices $u,v$ but not the edge $uv$.
\end{proof}

For a subfamily $\mathcal B\subseteq\mathcal A_{\mathcal T}(G)$, write
\(
    V(\mathcal B)=\bigcup_{A\in\mathcal B}A
\)
for the union of its vertex sets.

\begin{claim}\label{claim: atom-sparsity}
For every nonempty subfamily $\mathcal B\subseteq\mathcal A_{\mathcal T}(G)$,
we have $|V(\mathcal B)|\ge|\mathcal B|+d$.
\end{claim}
\begin{proof}
We proceed by induction on $|V(G)|$, with the case $|V(G)|=d+1$
being immediate.
Let $G_1,G_2$ be the two children of the root, and let
$\mathcal B_i=\mathcal B\cap\mathcal A_{\mathcal T_i}(G_i)$,
where $\mathcal T_i$ is the subtree rooted at $G_i$.
If either $\mathcal B_i$ is empty, the claim follows directly
by induction. Otherwise, since $|V(G_1)\cap V(G_2)|=d$,
the induction hypothesis gives
\[
    |V(\mathcal B)|
    \ge |V(\mathcal B_1)|+|V(\mathcal B_2)|-d
    \ge |\mathcal B_1|+|\mathcal B_2|+d
    =|\mathcal B|+d.
\]
\end{proof}

We say that $\mathcal B$ is \emph{tight} if
$|V(\mathcal B)|=|\mathcal B|+d$.

\begin{proof}[Second proof of Theorem~\ref{thm:atom-reconstruction}]
We show that two distinct vertices $u,v$ are nonadjacent in $G$ if
and only if there is a tight subfamily
$\mathcal B\subseteq\mathcal A_{\mathcal T}(G)$ whose union contains
both $u$ and $v$ but none of whose atoms contains both.

Suppose that $uv\notin E(G)$. By Claim~\ref{claim: non_edge_criterion},
there exists a node $H$ in $\mathcal T$ whose split separates $u$
and $v$. Let $\mathcal B$ be the family of leaves of the subtree
rooted at $H$. Since $V(\mathcal B)=V(H)$, we have
$u,v\in V(\mathcal B)$. However, no atom in $\mathcal B$ contains
both vertices, as they lie on opposite sides of the split at $H$.
Finally, $\mathcal B$ is tight by Lemma~\ref{lem:decomposition-leaves},
as required.

Conversely, suppose that $uv\in E(G)$ and let $\mathcal B$ be a
tight subfamily of $\mathcal A_{\mathcal T}(G)$ such that $u,v\in V(\mathcal B)$.
We show by induction on $|V(G)|$ that some atom in $\mathcal B$
contains both $u$ and $v$. The case $|V(G)|=d+1$ is immediate.

Let $G_1,G_2$ be the two children of the root of $\mathcal T$,
and denote by $\mathcal A_i$ the family of leaves of the subtree
rooted at $G_i$. Write $\mathcal B_i=\mathcal B\cap\mathcal A_i$.
Since $V(\mathcal B_1)\cap V(\mathcal B_2)$ is contained in the
separator $S=V(G_1)\cap V(G_2)$, it has size at most $d$.
If either $\mathcal B_i$ is empty, the claim follows directly
by induction. Otherwise, by Claim~\ref{claim: atom-sparsity},
\[
\begin{aligned}
    |V(\mathcal B)|
    &\ge |V(\mathcal B_1)|+|V(\mathcal B_2)|-d\\
    &\ge |\mathcal B_1|+|\mathcal B_2|+d\\
    &=|\mathcal B|+d.
\end{aligned}
\]
Since $\mathcal B$ is tight, equality holds throughout.
Consequently, both $\mathcal B_1$ and $\mathcal B_2$ are tight and
\[
    V(\mathcal B_1)\cap V(\mathcal B_2)=S.
\]
Since $uv\in E(G)$, the vertices $u$ and $v$ cannot lie on opposite
sides of the separator. Moreover, every vertex of $S$ belongs to
both $V(\mathcal B_1)$ and $V(\mathcal B_2)$.
It follows that $u,v\in V(\mathcal B_i)$ for some $i\in\{1,2\}$.
As $uv\in E(G_i)$ and $\mathcal B_i$ is tight, the induction
hypothesis yields an atom in $\mathcal B_i$ containing both
$u$ and $v$. This proves the characterization. Since it determines
every nonedge of $G$ from $\mathcal A_{\mathcal T}(G)$, it determines $G$.
\end{proof}

\section{The pure condition of weakly saturated graphs}\label{sec:pure-condition}

In this section, we investigate the connection between the pure condition
of a minimally $K_r$-weakly saturated graph and its decomposition into atoms.
We first derive a formula for the pure condition of a minimally $d$-rigid
graph $G$ with a separator $S$ of size $d$.
The formula expresses the pure condition of $G$ as a sum over all
allocations of the missing edges on $S$ to the two sides of the separator,
where each summand is, up to sign, the product of the pure conditions
of the two augmented sides.
When $G$ is minimally $K_r$-weakly saturated, the uniqueness of the
allocation that makes both augmented sides minimally $d$-rigid implies
that only one summand is nonzero.
Iterating this factorization along a decomposition tree yields the
bracket factorization stated in Theorem~\ref{thm: PC}.

\subsection{Splitting the pure condition at a separator}

\begin{lemma}\label{lem:pure-condition-decomposition}
Let $G$ be a minimally $d$-rigid graph with a separator $S$ of size $d$, and let $U_1,U_2$ be the sides of
an $S$-decomposition.
Write $F=\binom{S}{2}\setminus E(G)$ and $H_i(F_i)=G[U_i]+F_i$ for $F_i\subseteq F$.
Then
\[
  P_G=\sum_{F=F_1\mathbin{\dot\cup}F_2}
          \varepsilon(F_1,F_2)\,P_{H_1(F_1)}P_{H_2(F_2)},
\]
where the sum is over partitions for which $|E(H_i(F_i))|=d|U_i|-\binom{d+1}{2}$ for $i=1,2$, and each
$\varepsilon(F_1,F_2)$ is a sign.
\end{lemma}

\begin{proof}
Choose the same ordered tie-down $T$, with the vertices of $S$
as anchors, for $G$, the two augmented sides, and the complete
graph on $S$.
Throughout the proof, we work over the field of rational functions
in the vertex and tie-down coordinates.

Let $C$ be the matrix consisting of the rigidity rows of $G[S]$
and the rows of $T$, restricted to the $d|S|$ columns corresponding to $S$.
Similarly, let $D$ be the matrix of rigidity rows corresponding to
the missing edges $F$, ordered arbitrarily.
Then
\[
    B=\begin{pmatrix} C\\ D\end{pmatrix}
\]
is the tied-down rigidity matrix of the complete graph on $S$,
up to row ordering. In particular, $B$ is a $d^2\times d^2$ matrix
with $\det B=\pm Q_T\ne0$.

Order the columns of $R_T=R(G,p;T)$ according to the partition
$U_1\setminus S$, $S$, and $U_2\setminus S$, and order its rows by first listing the rigidity rows of
$E(G[U_1])\setminus E(G[S])$, followed by the rows of $C$,
and finally the rigidity rows of $E(G[U_2])\setminus E(G[S])$.
With this ordering, we have
\[
    R_T=
    \begin{pmatrix}
        A_1&L_1&0\\
        0&C&0\\
        0&L_2&A_2
    \end{pmatrix}.
\]
For $i=1,2$, write $n_i=|U_i\setminus S|$ and
$m_i=|E(G[U_i])\setminus E(G[S])|$, so that $A_i$ has
$m_i$ rows and $dn_i$ columns.

We now multiply the middle block of columns of $R_T$ by $B^{-1}$.
Since $CB^{-1}=(I\;0)$, we can expand the resulting determinant
along the rows corresponding to $C$, obtaining
\[
    \frac{\det R_T}{\det B}
    =\pm\det
    \begin{pmatrix}
        A_1&M_1&0\\
        0&M_2&A_2
    \end{pmatrix},
\]
where $M_i$ consists of the last $|F|$ columns of $L_iB^{-1}$,
which are naturally indexed by the edges of $F$.
For $J\subseteq F$, denote by $M_i[J]$ the restriction of $M_i$
to the columns indexed by $J$.

Expanding this determinant along its first $m_1$ rows, we observe
that every nonzero term must use all the columns of $A_1$ and
none of the columns of $A_2$ in the upper minor.
The remaining columns of the upper minor thus correspond to
a subset $F_2\subseteq F$ of size $m_1-dn_1$.
Writing $F_1=F\setminus F_2$, we obtain
\[
    \frac{\det R_T}{\det B}
    =
    \sum_{F=F_1\mathbin{\dot\cup}F_2}
    \pm\det\begin{pmatrix}A_1&M_1[F_2]\end{pmatrix}
    \det\begin{pmatrix}M_2[F_1]&A_2\end{pmatrix},
\]
where the sum is over partitions for which both minors are square,
or equivalently, partitions satisfying the edge-count condition
in the statement.

It remains to relate these two minors to the pure conditions of
the augmented sides $H_i(F_i)$.
Let $R_i=R(H_i(F_i),p;T)$, and apply to $R_i$ the same change
of columns corresponding to $S$ as above.
Since $BB^{-1}=I$, the rows corresponding to $C$ and to the
added edges $F_i$ become distinct rows of the identity matrix.
Expanding along these rows leaves precisely the columns indexed
by $F_{3-i}$, together with the columns corresponding to
$U_i\setminus S$. Hence
\[
    \frac{\det R_1}{\det B}
    =\pm\det\begin{pmatrix}A_1&M_1[F_2]\end{pmatrix},
    \qquad
    \frac{\det R_2}{\det B}
    =\pm\det\begin{pmatrix}M_2[F_1]&A_2\end{pmatrix}.
\]
Substituting these identities into the expansion above gives
\[
    (\det B)(\det R_T)
    =
    \sum_{F=F_1\mathbin{\dot\cup}F_2}
    \pm(\det R_1)(\det R_2).
\]
Finally, recall that $\det B=\pm Q_T$. By the pure-condition factorization,
\[
    \det R_T=\pm Q_T P_G,
    \qquad
    \det R_i=\pm Q_T P_{H_i(F_i)}.
\]
Substituting these expressions into the preceding identity gives
\[
    \pm Q_T^2 P_G
    =
    \sum_{F=F_1\mathbin{\dot\cup}F_2}
    \pm Q_T^2 P_{H_1(F_1)}P_{H_2(F_2)}.
\]
Since $Q_T\ne0$, we may cancel the common factor $Q_T^2$ and absorb
the sign on the left-hand side into the signs of the summands, obtaining
\[
    P_G=
    \sum_{F=F_1\mathbin{\dot\cup}F_2}
    \pm P_{H_1(F_1)}P_{H_2(F_2)},
\]
as claimed.
\end{proof}

\begin{lemma}\label{lem: PC multiplicative}
Let $G$ be minimally $K_r$-weakly saturated, and let $G_1,G_2$ be the two augmented graphs given by
Theorem~\ref{thm: decomposition} for a fixed separator and choice of sides.
Then $P_G=\pm P_{G_1}P_{G_2}$.
\end{lemma}

\begin{proof}
By Lemma~\ref{lem: unique decomposition}, the partition producing $G_1,G_2$ is the unique one for which both
augmented graphs are $d$-rigid.
Its term is therefore the only nonzero term in Lemma~\ref{lem:pure-condition-decomposition}.
\end{proof}

We can now complete the proof of two main theorems.

\begin{proof}[Proof of Theorem~\ref{thm: PC}]
Fix a decomposition tree $\mathcal T$ of $G$. At each internal node $H$ with children $H_1,H_2$, Lemma~\ref{lem: PC multiplicative} gives $P_H=\pm P_{H_1}P_{H_2}$.
Iterating from the root to the leaves expresses $P_G$, up to sign, as the product of the pure conditions of the leaves.
The leaf on vertex set $A$ is a copy of $K_{d+1}$, so its pure condition is $\pm[A]$~\cite[Corollary~4.2]{white1983algebraic}.
Since the leaf sets of $\mathcal T$ are pairwise distinct by Lemma~\ref{lem:decomposition-leaves}, we obtain
\[
    P_G=\pm\prod_{A\in\mathcal A_{\mathcal T}(G)}[A],
\]
as claimed.
\end{proof}

\noindent\emph{Remark.}
Since the $n-d$ atoms are distinct and their brackets are pairwise
nonassociate irreducible polynomials, $P_G$ is squarefree.
Moreover, each bracket containing $v$ has degree one in the
coordinates of $p(v)$, while all other brackets are independent
of these coordinates.
Hence the degree of $P_G$ in the coordinates of $p(v)$ equals
the number of atoms containing $v$, which, by
Lemma~\ref{lem:decomposition-leaves}, is $\deg_G(v)-d+1$.
This recovers, for minimally $K_r$-weakly saturated graphs,
the degree formula of White and Whiteley~\cite[Lemma~4.3]{white1983algebraic}.

\begin{proof}[Proof of Theorem~\ref{thm: atoms}]
Let $\mathcal T$ and $\mathcal T'$ be two decomposition trees of $G$. By Theorem~\ref{thm: PC}, the two trees give factorizations of the same polynomial $P_G$.
Each bracket $[A]$ is irreducible in the polynomial ring over $\mathbb Q$ in the vertex coordinates. Indeed, fix $a\in A$ and replace $p(v)$ by $p(v)-p(a)$ for $v\in A\setminus\{a\}$. In these coordinates $[A]$ is, up to sign, the determinant of a generic $d\times d$ matrix.
Moreover, brackets indexed by distinct vertex sets are nonassociate, since $[A]$ depends on the coordinates of precisely the vertices in $A$.
Unique factorization therefore gives $\mathcal A_{\mathcal T}(G)=\mathcal A_{\mathcal T'}(G)$. Denote this common family by $\mathcal A(G)$.

By Lemma~\ref{lem:decomposition-leaves}, each of the $n-d=n-r+2$ atoms occurs exactly once in every decomposition, and each vertex $v$ lies in exactly $\deg_G(v)-d+1=\deg_G(v)-r+3$ atoms.
Finally, Theorem~\ref{thm:atom-reconstruction} shows that the leaf sets of any one decomposition tree determine $G$, so the map $G\mapsto\mathcal A(G)$ is injective.
\end{proof}

White and Whiteley conjectured that, in each fixed dimension $d$, the pure condition
determines a minimally $d$-rigid graph~\cite[Remark~3, pp.~504--505]{white1983algebraic}.
Theorems~\ref{thm: PC} and~\ref{thm: atoms} verify this conjecture within the class of
minimally $K_{d+2}$-weakly saturated graphs.

\subsection{From general-position planar rigidity to \texorpdfstring{$K_4$}{K4}-weak saturation}

We prove the planar converse to Kalai's theorem by induction on the
number of vertices. Let $G$ be a minimally $d$-rigid graph on at
least $d+2$ vertices, and suppose that every general-position
realization of $G$ in $\mathbb R^d$ is infinitesimally rigid.
Since $G$ is $d$-connected, Lemma~\ref{lem:connectivity} gives a
separator of size $d$. In the plane, the separator has at most one
missing edge, so the required edge counts determine its allocation
uniquely. This gives a factorization of the pure condition and
allows us to apply induction to the two augmented sides. In higher
dimensions, the edge counts alone may allow several allocations.

\begin{proof}[Proof of Theorem~\ref{thm: converse}]
The forward implication is Theorem~\ref{thm:kalai-rigidity}.
For the converse, we prove by induction on $n=|V(G)|$
that if every general-position realization of $G$ in $\mathbb R^2$ is infinitesimally rigid, then $G$ is $K_4$-weakly saturated.
The case $n=3$ is immediate.

Since $G$ is $2$-rigid, it is $2$-connected.
By Lemma~\ref{lem:connectivity}, it therefore admits a separator
$S=\{x,y\}$ of size two.
Fix an $S$-decomposition with sides $U_1,U_2$, and write
$H_i=G[U_i]$ and $n_i=|U_i|$.
By the minimal $2$-rigidity of $G$, we have
$|E(H_i)|\le 2n_i-3$ for $i=1,2$.
Since $n_1+n_2=n+2$ and
\[
    |E(H_1)|+|E(H_2)|
    \ge |E(G)|
    =2n-3
    =(2n_1-3)+(2n_2-3)-1,
\]
at least one of these inequalities is an equality.
By symmetry, assume that $|E(H_1)|=2n_1-3$ and set
\[
    G_1=H_1,\qquad G_2=H_2+xy.
\]
It follows that $|E(G_2)|=2n_2-3$.
Thus, assigning the separator edge $xy$ to the second side, if needed,
is the unique way to obtain two augmented sides with the required
edge counts.
The rigidity rows of $G_1$ are generically independent since they are a subset of those
of $G$. Thus its edge count makes $G_1$ minimally $2$-rigid, and the planar separator
formula of White and Whiteley~\cite[Table~3a, case~3.1]{white1983algebraic} gives
\[
    P_G=\pm P_{G_1}P_{G_2}.
\]
This identity also follows from Lemma~\ref{lem:pure-condition-decomposition}.
Since $P_G\not\equiv0$, $G_2$ is minimally $2$-rigid as well. Furthermore, since every general-position realization
of either side extends to one of $G$, neither factor vanishes
at a general-position realization of its respective graph.
Thus, by induction, both $G_1$ and $G_2$ are $K_4$-weakly saturated.

Starting from $G$, we first complete the clique on $U_1$.
In particular, the edge $xy$ is now present, allowing us to
complete the clique on $U_2$. Finally, every remaining missing
edge $uv$ completes a copy of $K_4$ on $\{u,v,x,y\}$.
Hence $G$ is $K_4$-weakly saturated.
\end{proof}

\begin{example}\label{ex:planar-converse}
To see why Theorem~\ref{thm: converse} requires minimality, start with $K_{4,4}$ with
parts $A,B$, delete an edge $xy$ with $x\in A$ and $y\in B$, and add
a vertex $v$ adjacent to $x,y$ and a third vertex $z\in A$.
The resulting graph $G$ has only one triangle, $vyz$, so it contains
no copy of $K_4$ minus an edge. Thus $K_4$-percolation cannot start.

To see that every general-position realization of $G$ in the plane is
infinitesimally rigid, first observe that $G+xy$ is $K_4$-weakly
saturated. Indeed, we may add $xz$ using $v,y$, complete $B$ using
$x,z$, and then complete $A$ using any two vertices of $B$. Finally,
$x,z$ allow us to add all remaining edges incident to $v$.
Now fix a general-position realization $p$. The four points in each
part admit an affine dependence with all coefficients nonzero. By
Bolker and Roth~\cite[Theorem~1]{bolkerroth1980bipartite}, the tensor
product of these dependences gives an equilibrium stress on $K_{4,4}$
that is nonzero on $xy$. Hence the rigidity row of $xy$ lies in the
span of the rows of $R(G,p)$. It follows that $(G,p)$ has the same
rigidity rank as $(G+xy,p)$, which is infinitesimally rigid by
Kalai's theorem.
\end{example}

\section{Counting minimally \texorpdfstring{$K_r$}{K\_r}-weakly saturated graphs}\label{sec:counting}
We now turn to the enumerative application of our decomposition.
Following the approach of Gruda and the second author~\cite{GrudaPeled},
we focus on counting minimally $K_r$-weakly saturated graphs with
minimum degree at least $d+1$, where $d=r-2$.
This reduction is motivated by the fact that every minimally
$K_r$-weakly saturated graph (respectively, minimally $d$-rigid graph)
$G$ on the vertex set $[n]$ can be obtained by the following
construction:
\begin{enumerate}
    \item Choose a subset $C\subseteq[n]$ of size $k$, where
    $d+1\le k\le n$.
    \item \emph{Core:} If $k=d+1$, take $G[C]=K_C$.
    Otherwise, take $G[C]$ to be a minimally $K_r$-weakly saturated
    (respectively, minimally $d$-rigid) graph with minimum degree
    at least $d+1$.
    \item \emph{Mantle:} Add the remaining $n-k$ vertices one at a time,
    joining each new vertex to exactly $d$ of the vertices already
    present.
\end{enumerate}
If $k>d+1$, then $G[C]$ is precisely the $(d+1)$-core of $G$,
whereas the case $k=d+1$ corresponds to an empty $(d+1)$-core.
In both cases, $G[C]$ has $k$ vertices and $dk-\binom{d+1}{2}$ edges.
The two classes of graphs differ only in the choice of the core:
for a fixed vertex set $C$, the possible mantles are independent
of the choice of $G[C]$.

Let $\mathcal G_k^{(d+1)}$ denote the family of graphs on $[k]$
with $dk-\binom{d+1}{2}$ edges and minimum degree at least $d+1$.
We recall the following results from \cite{GrudaPeled}.

\begin{theorem}[{\cite[Theorem~1.2 and Corollary~1.4]{GrudaPeled}}]
\label{thm: enumeration_rigid}
Fix $d\ge 2$.
\begin{enumerate}
    \item The number of minimally $d$-rigid graphs on $[k]$
    with minimum degree at least $d+1$ is
    $(1-o(1))^k|\mathcal G_k^{(d+1)}|$ as $k\to\infty$.

    \item There exists a constant $\alpha_d\in(0,1)$ such that,
    for every $\varepsilon>0$, there exists a constant
    $c_\varepsilon>0$ for which the following holds:
    if $G$ is a uniformly random minimally $d$-rigid graph on $[n]$,
    then the probability that the size of its $(d+1)$-core deviates
    from $\alpha_d n$ by more than $\varepsilon n$ is at most
    $e^{-c_\varepsilon n}$ for all sufficiently large $n$.
\end{enumerate}
\end{theorem}

In view of this theorem and the common mantle construction,
it suffices, in order to prove Theorem~\ref{thm: enumeration},
to show that the number of minimally $K_r$-weakly saturated
graphs on $[k]$ with minimum degree at least $d+1$ is exponentially
smaller than $|\mathcal G_k^{(d+1)}|$ for all sufficiently large $k$.

We note that for $d=2$, Theorem~\ref{thm: enumeration} follows from
this reduction and Kolesnik's upper bound~\cite{kolesnik2022sharp}
on the number of minimally $K_4$-weakly saturated graphs on $[k]$
with minimum degree at least three.

\subsection{Core-atomic families}

This is where our decomposition into atoms comes into play.
Let $V$ be a set of size at least $d+1$. We define an
\emph{atomic family} on $V$ recursively. If $|V|=d+1$, the only
atomic family on $V$ is $\{V\}$. If $|V|>d+1$, a family
$\mathcal F\subseteq\binom{V}{d+1}$ is atomic if and only if
$\mathcal F=\mathcal F_1\cup\mathcal F_2$, where each $\mathcal F_i$
is atomic on a proper subset $V_i\subsetneq V$, such that $V_1\cup V_2=V$,
and $|V_1\cap V_2|=d$.
An atomic family on $V$ is called \emph{core-atomic} if every vertex of $V$ belongs to at least two of its members.

By Theorem~\ref{thm: atoms}, the map assigning to each minimally
$K_r$-weakly saturated graph $G$ its set of atoms is an injection
into the family of atomic families.
Moreover, if $G$ has minimum degree at least $d+1$, then every
vertex belongs to at least $(d+1)-d+1=2$ atoms, so its family
of atoms is core-atomic.

Thus, the number $a_d(k)$ of core-atomic families on $[k]$ is an upper bound on the number of minimally $K_r$-weakly saturated graphs on $[k]$ with minimum degree at least $d+1$.
We derive the counting bounds in Section~\ref{sec:counting-core-atomic}
and complete the proof in Appendix~\ref{app:enumeration}.

\begin{proposition}\label{prop:counting-atoms}
Fix $d\ge2$. There exists a constant $\nu_d>0$ such that, for all
sufficiently large $k$,
\[
    a_d(k)\le e^{-\nu_d k}|\mathcal G_k^{(d+1)}|.
\]
\end{proposition}

Before proving the proposition, we show how it implies
Theorem~\ref{thm: enumeration}.

\begin{proof}[Proof of Theorem~\ref{thm: enumeration}]
Let $G$ be a uniformly random minimally $d$-rigid graph on $[n]$,
and let $C$ be its $(d+1)$-core.
By Theorem~\ref{thm: enumeration_rigid}(2), there exist constants
$\alpha_d\in(0,1)$ and $c>0$ such that
\[
    \Pr(|V(C)|<\alpha_d n/2)\le e^{-cn}
\]
for all sufficiently large $n$.

Fix $W\subseteq[n]$ of size $k\ge\alpha_d n/2$ and consider
the conditional distribution of $G$ given $V(C)=W$.
Note that deleting a vertex of degree $d=r-2$ preserves $K_r$-weak saturation
in both directions (see~\cite[pp.~28, 30]{bollobas1968weakly}). Thus, whenever $C$ is nonempty, $G$ is $K_r$-weakly saturated
if and only if $C$ is. In addition, conditional on $V(C)=W$, the core $C$ is uniformly distributed
over the minimally $d$-rigid graphs on $W$ with minimum degree
at least $d+1$, since each such graph admits the same number
of mantles.

By Theorem~\ref{thm: enumeration_rigid}(1), there are
$(1-o(1))^k|\mathcal G_k^{(d+1)}|$ such graphs,
of which at most $a_d(k)$ are $K_r$-weakly saturated.
Hence, by Proposition~\ref{prop:counting-atoms},
\[
\begin{aligned}
    \Pr(G\text{ is }K_r\text{-weakly saturated}\mid V(C)=W)
    &\le \frac{a_d(k)}
    {(1-o(1))^k|\mathcal G_k^{(d+1)}|}\\
    &\le e^{-\nu_d k+o(k)}\\
    &\le e^{-\nu_d\alpha_d n/4},
\end{aligned}
\]
where the last inequality holds for all sufficiently large $n$,
uniformly over $k\ge\alpha_d n/2$.

Averaging over the choice of $W$ and accounting for the probability
that $|V(C)|<\alpha_d n/2$, we obtain
\[
    \Pr(G\text{ is }K_r\text{-weakly saturated})
    \le e^{-cn}+e^{-\nu_d\alpha_d n/4}
    \le e^{-\rho n}
\]
for some constant $\rho>0$ and all sufficiently large $n$, as claimed.
\end{proof}

\subsection{Counting core-atomic families}\label{sec:counting-core-atomic}

Every atomic family on $k$ vertices has $k-d$ members. This follows by induction, since at
each split the two subfamilies are disjoint and their ground sets meet in exactly $d$ vertices.
We count atomic families by choosing an atomic subfamily on $s$ vertices and then counting
the possible choices for the remaining $k-s$ members.

\begin{lemma}\label{lem:medium-piece}
Fix $0<a<1/2$.
For all sufficiently large $k$, every atomic family $\mathcal F$ on $[k]$ contains an atomic subfamily $\mathcal H$
on a set $S$ whose size $s$ satisfies $ak\le s\le2ak$.
The remainder $\mathcal F\setminus\mathcal H$ has $k-s$ members.
If $\mathcal F$ is core-atomic, then every vertex outside $S$ belongs to at least two members of the remainder.
\end{lemma}
\begin{proof}
Follow a larger child in a decomposition of $\mathcal F$ until its ground set first has size at most $2ak$.
Such a child exists for $2ak\ge d+1$.
If its parent has $u>2ak$ vertices, the two child sizes sum to $u+d$, so the larger child has more than $ak$
vertices.
Take $\mathcal H$ to be its family and $S$ its ground set.
Then $|\mathcal F\setminus\mathcal H|=(k-d)-(s-d)=k-s$, and every occurrence of a vertex outside $S$ lies in
the remainder.
\end{proof}

Let $t_d(k)$ count all atomic families on $[k]$. Fix $0<\beta<1/2$.
Choose the ground set $S$ of a subfamily given by Lemma~\ref{lem:medium-piece}
with $a=\beta$, and choose an atomic family on $S$. Allowing any $k-s$ distinct $(d+1)$-sets
for the remainder gives
\begin{equation}\label{eq:unrestricted-families}
t_d(k)\le\sum_{\beta k\le s\le 2\beta k}
\binom{k}{s} t_d(s)\binom{\binom{k}{d+1}}{k-s}.
\end{equation}

For core-atomic families we can count the remainder more precisely. Fix $0<a<1/2$ and apply
Lemma~\ref{lem:medium-piece} with this $a$. Given $S$ of size $s$, write $N=k-s$.
Let $R_d(s,N)$ count the families of $N$ distinct $(d+1)$-sets on $[k]$ in which
every vertex outside $S$ occurs at least twice. Then
\begin{equation}\label{eq:degree-families}
a_d(k)\le\sum_{ak\le s\le 2ak}\binom{k}{s} t_d(s)R_d(s,k-s).
\end{equation}
To bound $R_d(s,N)$, order the $N$ sets in each such family and the $d+1$ vertices within each set.
Each family gives $N!((d+1)!)^N$ distinct words. A vertex in $S$ may occur any number
of times, while a vertex outside $S$ must occur at least twice. Their exponential
generating functions are therefore $e^z$ and $e^z-1-z$, respectively. Counting all
words with these multiplicities, including those with repeated vertices in a block, gives
\begin{equation}\label{eq:remainder-words}
R_d(s,N)\le
\frac{((d+1)N)!}{N!((d+1)!)^N}
[z^{(d+1)N}]\,e^{sz}(e^z-1-z)^N.
\end{equation}

For $d\ge4$, the unrestricted count~\eqref{eq:unrestricted-families} already gives an
exponential saving compared with $|\mathcal G_k^{(d+1)}|$. For $d=2,3$, we use
the additional restriction in~\eqref{eq:degree-families} and~\eqref{eq:remainder-words}.
The remainder of the proof of Proposition~\ref{prop:counting-atoms} consists of technical
estimates, which we carry out in Appendix~\ref{app:enumeration}.

\section{Minimally \texorpdfstring{$K_r$}{K\_r}-weakly saturated graphs percolate fast}\label{sec:percolation-time}

In this section we prove Theorem~\ref{thm: percolation time}.
Our proof relies on extending the notion of a decomposition
tree from minimally $K_r$-weakly saturated graphs to a larger class of $K_r$-weakly saturated graphs, which arises naturally during the percolation process.

We say that a $K_r$-weakly saturated graph $H$ on at least
$r-1$ vertices is \emph{decomposable} if it is a complete
graph, or if there exist a separator $S$ of size $r-2$,
an $S$-decomposition $(U_1,U_2)$ of $H$, and a partition
\[
    \binom{S}{2}\setminus E(H)=F_1\mathbin{\dot\cup}F_2
\]
such that, for each $i\in\{1,2\}$, (i) the augmented side
$H_i=H[U_i]+F_i$ is decomposable and (ii) every copy of $K_r$
in $H_i$ is already present in $H[U_i]$.

A recursive application of this definition yields a binary
decomposition tree $\mathcal T$ of a decomposable graph $H$, whose nodes are
decomposable graphs and whose leaves are complete
graphs on at least $r-1$ vertices.
We can thus identify a leaf with its vertex set $A$, bearing in mind
that the graph at the leaf is $K_A$, even though $H[A]$ need not be complete.

By Theorem~\ref{thm: decomposition}, every minimally
$K_r$-weakly saturated graph is decomposable. Indeed,
the augmented sides in its decomposition tree are
themselves minimally $K_r$-weakly saturated, and hence
contain no copy of $K_r$. 

To prove Theorem~\ref{thm: percolation time}, we show that adding
a suitable subset of the edges available in the first percolation round gives
a decomposable graph with one fewer leaf in its decomposition tree.
For a minimally $K_r$-weakly saturated graph on $n$ vertices,
the tree initially has $n-r+2$ leaves, so the percolation process completes in at most $n-r+1$ rounds.

\begin{lemma}\label{lem:percolation-round}
Let $G$ be a decomposable graph that has a decomposition
tree $\mathcal T$ with $\ell\ge2$ leaves, and let $G_1$ be the graph
obtained from $G$ after one round of the $K_r$-bootstrap
percolation process.
Then there exists a decomposable graph $G'$ with a decomposition tree
$\mathcal T'$ having $\ell-1$ leaves such that
\[
    G\subsetneq G'\subseteq G_1.
\]
\end{lemma}

\begin{proof}
We start with two observations relating cliques in $G$ to leaves of $\mathcal T$.
First, every clique $A$ on at least $r-1$ vertices in $G$ is contained
in a unique leaf of $\mathcal T$. At each split, the clique lies on one side,
and it cannot lie on both since the separator has only $r-2$ vertices.
Second, if $K_A$ is a leaf of $\mathcal T$ with $|A|\ge r$, then the induced subgraph $G[A]$ is complete.
Indeed, by condition (ii) augmenting a side creates no new copy of $K_r$, so $A$ induces a complete subgraph in all the ancestors of $K_A$ in $\mathcal T$, including $G$. 

Since $G$ is $K_r$-weakly saturated and is not complete,
there exists a set $W$ of $r$ vertices such that
$G[W]$ is a complete graph minus a single edge, say $xy$.
Let $K_A$ and $K_B$ be the leaves of $\mathcal T$ containing the $(r-1)$-cliques 
$W\setminus\{x\}$ and $W\setminus\{y\}$, respectively.
We argue that both $G[A]$ and $G[B]$ are complete. Indeed, either $A=W\setminus \{x\}$ or it has at least $r$
vertices, in which case the second observation applies. The same argument applies to $B$.

In addition, the leaves $K_A$ and $K_B$ are distinct since $xy\notin E(G)$. 
Let $H$ be their lowest common ancestor in $\mathcal T$ and let $H_1,H_2$
be its children, with $K_A$ in the subtree rooted at $H_1$ and $K_B$
in the subtree rooted at $H_2$. Since
\[
    W\setminus\{x,y\}\subseteq A\cap B\subseteq V(H_1)\cap V(H_2)
\]
and both outer sets have size $r-2$, we conclude that $A\cap B$ is the separator at $H$.

\medskip

Set $G'=G\cup K_{A\cup B}$. Since $K_A\cup K_B\subseteq G$, every
missing edge on $A\cup B$ joins $A\setminus B$ to $B\setminus A$.
Its endpoints together with the $r-2$ vertices of $A\cap B$ form a
copy of $K_r$ when the edge is added. All these edges, including $xy$,
are therefore added in the first round, so $G\subsetneq G'\subseteq G_1$.

We now construct a decomposition tree of $G'$ with $\ell-1$ leaves
by replacing $K_A$ and $K_B$ with $K_{A\cup B}$.
Since $A\cap B$ induces a complete graph in $G$,
no edges are allocated to either side at this split,
and hence $H=H_1\cup H_2$.

First, we modify $\mathcal T$ at every node outside the subtree rooted at $H$. Namely, 
set $J=E(G')\setminus E(G)$, and for every node $K$ of $\mathcal T$ that is not a proper descendant of $H$, put $K':=K+\left(J\cap\binom{V(K)}{2}\right)$.
Now let $K\ne H$ be such an internal node of $\mathcal T$. First, we claim that the separator $S$ of $K$ in $\mathcal T$ is also a separator of $K'$. Indeed, in the original decomposition tree $\mathcal T$, the endpoints of every edge $uv\in J$ are separated at $H$, and are therefore not separated by any other split in $\mathcal T$. Second, suppose that $K_i:=K[U_i]+F_i$, $i=1,2$, are the children of $K$ in $\mathcal T$. Then, letting $F_i'=F_i\setminus J$, we have
\[
    K_i'=K_i+\left(J\cap\binom{U_i}{2}\right)
        =K'[U_i]+F_i', \qquad i=1,2,
\]
since every edge of $F_i\cap J$ is already present in $K'[U_i]$.
Moreover, $F_1'$ and $F_2'$ partition the edges on $S$ that are still
missing in $K'$, so this allocation gives $K_1'$ and $K_2'$ as the
two augmented sides.

To construct $\mathcal T'$, we replace each node $K$ outside the
subtree rooted at $H$ by $K'$ and replace that subtree by the
decomposition of $H'=H\cup K_{A\cup B}$ described next.
Once the construction is complete, we will verify condition~(ii)
at every split of $\mathcal T'$.

Since $H'=H_1\cup H_2\cup K_{A\cup B}$, we construct its decomposition
by following first the path from $H_1$ to $K_A$ and then the path from
$H_2$ to $K_B$.

For each node $K$ on the first path, put $K'=K\cup H_2\cup K_{A\cup B}$.
At $K=H_1$, this gives $K'=H'$. Suppose that in $\mathcal T$ the node
$K$ has children $K_i=K[U_i]+F_i$, $i=1,2$, labelled so that $K_1$
is the child on the path to $K_A$. We use the sides
\[
    U_1'=U_1\cup V(H_2),\qquad U_2'=U_2.
\]
Indeed, $H_2\cup K_{A\cup B}$ meets $K$ precisely in the clique $K_A$,
and $A\subseteq U_1$. Thus the two sides still meet in $S=U_1\cap U_2$,
and no edge joins them outside $S$. Moreover, $K'[S]=K[S]$, so we retain
the allocation $F_1,F_2$. The resulting augmented sides are
\[
    K'[U_1']+F_1=K_1\cup H_2\cup K_{A\cup B},
    \qquad K'[U_2']+F_2=K_2.
\]
We therefore continue along the first child and use the original
decomposition of the second.
The first path in $\mathcal T$ ends at the leaf $K_A$.
By the replacement rule, the corresponding node in $\mathcal T'$ is
\[
    K_A\cup H_2\cup K_{A\cup B}=H_2\cup K_{A\cup B}.
\]
To decompose $H_2\cup K_{A\cup B}$, we follow the path from $H_2$ to
$K_B$ in $\mathcal T$, replacing each node $K$ on this path by
$K'=K\cup K_{A\cup B}$. Suppose that in $\mathcal T$ the node $K$ has
children $K_i=K[U_i]+F_i$, $i=1,2$, labelled so that $K_1$ is the
child on the path to $K_B$. Since $K_{A\cup B}$ meets $K$ precisely
in the clique $K_B$ and $B\subseteq U_1$, the original separator
$S=U_1\cap U_2$ still gives a split of $K'$, now with sides
$U_1'=U_1\cup A$ and $U_2'=U_2$. The first side contains the whole
clique $K_{A\cup B}$, and the second meets it only in vertices of $B$,
so $K'[U_2']=K[U_2]$. In particular, $K'[S]=K[S]$, and retaining the
allocation $F_1,F_2$ gives the augmented sides
\[
    K'[U_1']+F_1=K_1\cup K_{A\cup B},
    \qquad K'[U_2']+F_2=K_2.
\]
The original leaf $K_B$ is thus replaced by
$K_B\cup K_{A\cup B}=K_{A\cup B}$, the new leaf of $\mathcal T'$.

\medskip

We now verify that the resulting tree is a valid decomposition of $G'$.
Note that every graph in the resulting tree is either obtained
from a graph in the original decomposition of $G$
by possibly adding edges, or is the union of
$K_{A\cup B}$ with one or two graphs from the original
decomposition, each containing $A$ or $B$.
Thus, all these graphs are $K_r$-weakly saturated,
since two $K_r$-weakly saturated graphs sharing at
least $r-2$ vertices have a $K_r$-weakly saturated union.

It remains to verify condition~(ii). Every leaf on at least $r$ vertices
induces a clique in $G'$. This holds for each retained leaf by our observation in the beginning of the proof, and for the new leaf $A\cup B$ by construction.
Any copy of $K_r$ in an augmented child lies in a leaf below it,
since its vertices lie on one side of each successive split. Thus
all its edges are present in $G'$ and hence in the parent, as required.

Finally, $\mathcal T'$ retains every leaf of $\mathcal T$ except $K_A$
and $K_B$, which are replaced by the single leaf $K_{A\cup B}$.
Thus $\mathcal T'$ is a decomposition tree of $G'$ with exactly $\ell-1$ leaves.
\end{proof}

\begin{proof}[Proof of Theorem~\ref{thm: percolation time}]
We show by induction on $\ell$ that a decomposable graph $G$ with a
decomposition tree having $\ell$ leaves percolates in at most $\ell-1$
rounds. If $\ell=1$, then $G$ is already complete. For $\ell\ge2$,
Lemma~\ref{lem:percolation-round} gives a graph $G'$ with a
decomposition tree having $\ell-1$ leaves. By induction, $G'$
percolates in at most $\ell-2$ rounds. Since the graph $G_1$ obtained
after the first round from $G$ contains $G'$, monotonicity gives the
same bound on the number of further rounds.

If $G$ is a minimally $K_r$-weakly saturated graph on $n$ vertices,
then by Lemma~\ref{lem:decomposition-leaves} its decomposition tree
has $n-r+2$ leaves. Thus $G$ percolates in at most $n-r+1$ rounds.
\end{proof}

\subsubsection*{Acknowledgements}

We thank Gil Kalai for many fruitful discussions, especially those that led to the question of whether infinitesimal rigidity in every general-position realization implies weak saturation. We are grateful to him for allowing us to include this question in the paper.
O.D. would also like to thank Iftach Oshry Freund for useful discussions. 

\subsubsection*{Declaration of AI use}

The main conceptual contribution of AI (ChatGPT 5.6 and 6) to this work was the suggestion to use generic global rigidity to study the vertex connectivity of minimally $K_r$-weakly saturated graphs. 
AI also helped us develop and simplify the technical proofs of Lemma~\ref{lem:pure-condition-decomposition} and
Proposition~\ref{prop:counting-atoms}.
Beyond these mathematical contributions, we used AI to improve the writing, clarity, and presentation of the manuscript. All mathematical arguments and results were carefully verified by the authors, who take full responsibility for the content of the paper.

\begingroup
\small
\let\paperbibliography\thebibliography
\renewcommand{\thebibliography}[1]{\paperbibliography{#1}\setlength{\itemsep}{2pt}}
\bibliographystyle{plain}
\bibliography{references}
\endgroup

\par\bigskip
\begingroup
\footnotesize
\raggedright
\indent\textsc{Oren Dubin, The Rachel and Selim Benin School of Computer Science and Engineering, The Hebrew University of Jerusalem, Jerusalem, Israel}\par\nobreak
\indent\textit{Email address:} \nolinkurl{oren.dubin@mail.huji.ac.il}\par
\smallskip
\indent\textsc{Yuval Peled, Einstein Institute of Mathematics, The Hebrew University of Jerusalem, Jerusalem, Israel}\par\nobreak
\indent\textit{Email address:} \nolinkurl{yuval.peled@mail.huji.ac.il}\par
\endgroup

\clearpage
\appendix
\section{Estimates for the enumeration of atomic families}\label{app:enumeration}

We prove Proposition~\ref{prop:counting-atoms}. We first bound the numbers $t_d(k)$ and $a_d(k)$
of atomic and core-atomic families on $[k]$, respectively, and then compare their exponential
rates with that of $|\mathcal G_k^{(d+1)}|$.

\subsection{Exponential bounds for atomic families}

For $0<u<1$ and $0<\beta<1/2$, put
\[
h_d(u)=(d-1)\frac{u}{1-u}\log u-2\log(1-u),
\qquad
\eta_d(\beta)=\max\{h_d(\beta),h_d(2\beta)\}.
\]
\begin{lemma}\label{lem:atomic-families}
For every fixed $0<\beta<1/2$,
\[
t_d(k)\le k^{dk}\exp\bigl((1-\log((d+1)!)+\eta_d(\beta)+o(1))k\bigr).
\]
\end{lemma}
\begin{proof}
We apply induction to~\eqref{eq:unrestricted-families}.
Write $L=1-\log((d+1)!)+\eta_d(\beta)$ and fix $c>L$.
We prove $t_d(k)\le M k^{dk}e^{ck}$ by induction, choosing $M$ to cover a sufficiently large initial range.
For $s=\alpha k$, use the induction hypothesis and the bounds
\[
\binom{k}{s}\le \alpha^{-s}(1-\alpha)^{-(k-s)},\qquad
\binom{\binom{k}{d+1}}{k-s}\le
\left(\frac{e k^d}{(d+1)!(1-\alpha)}\right)^{k-s}.
\]
The summand is then at most
\[
M k^{dk}\exp\!\left(k\left[c+(1-\alpha)
\bigl(1-\log((d+1)!)+h_d(\alpha)-c\bigr)\right]\right).
\]
On $[\beta,2\beta]$ we have $h_d(\alpha)\le\eta_d(\beta)$.
Indeed, the sign of $h'_d(u)$ is the sign of $(d-1)\log u+(d+1)(1-u)$.
This strictly concave function tends to $-\infty$ at $0$, vanishes at $1$, and has derivative $-2$ at $1$.
Thus $h_d$ decreases and then increases.
Summing over $s$ costs at most a factor of $k$, whereas the exponent saves at least $(1-2\beta)(c-L)k$
relative to $ck$.
This closes the induction for large $k$.
Letting $c\downarrow L$ proves the bound.
\end{proof}

Write
\[
f_j(x)=\sum_{\ell\ge j}\frac{x^\ell}{\ell!},
\qquad H(u)=-u\log u-(1-u)\log(1-u).
\]
For $0<u<1$, $x>0$, and $\eta\in\mathbb R$, define
\[
\begin{aligned}
\Psi_{d,x,\eta}(u)
={}&-(d-1)H(u)-\log((d+1)!)+u(1+x+\eta)\\
&+(1-u)\bigl((d+1)\log(d+1)-d+\log f_2(x)-(d+1)\log x\bigr).
\end{aligned}
\]
\begin{lemma}\label{lem:core-atomic-families}
Fix an integer $d\ge2$ and constants $a,\beta\in(0,1/2)$ and $x>0$.
Let $\eta=\eta_d(\beta)$ and $U_d(a,\beta,x)=\max\{\Psi_{d,x,\eta}(a),\Psi_{d,x,\eta}(2a)\}$.
Then, as $k\to\infty$,
\[
a_d(k)\le k^{dk}\exp\bigl((U_d(a,\beta,x)+o(1))k\bigr).
\]
\end{lemma}
\begin{proof}
Let $N=k-s$. The series in~\eqref{eq:remainder-words} has nonnegative coefficients.
Evaluation at $x>0$ thus gives
\[
R_d(s,N)\le
\frac{((d+1)N)!}{N!((d+1)!)^N}\,e^{sx}
\left(\frac{f_2(x)}{x^{d+1}}\right)^N.
\]

For a fixed $s=uk$, multiply this bound by $\binom{k}{s}t_d(s)$ as in~\eqref{eq:degree-families}.
The logarithm of the binomial coefficient is $kH(u)+O(\log k)$.
By Stirling's formula,
\[
\log\frac{((d+1)N)!}{N!}=dN\log N+
N\bigl((d+1)\log(d+1)-d\bigr)+O(\log k).
\]
Combining these estimates with Lemma~\ref{lem:atomic-families} and using
\[
ds\log s+dN\log N=dk\log k-dkH(u)
\]
gives the bound $k^{dk}\exp((\Psi_{d,x,\eta}(u)+o(1))k)$, uniformly in $u\in[a,2a]$.
The only nonlinear term in $\Psi_{d,x,\eta}$ is $-(d-1)H(u)$, which is convex.
Thus the maximum occurs at an endpoint.
Summing over the at most $k$ choices of $s$ proves the claim.
\end{proof}

\subsection{Comparison with the graph count}

We use the notation of Gruda and the second author~\cite{GrudaPeled} for the growth constant
of $\mathcal G_k^{(d+1)}$. Write $\pi_j(x)=\Pr(\operatorname{Poi}(x)\ge j)=e^{-x}f_j(x)$.
Let $\lambda_d^*$ be the unique positive parameter for which a Poisson random variable
conditioned to be at least $d+1$ has mean $2d$. Thus
\[
  \frac{\lambda_d^*\pi_d(\lambda_d^*)}{\pi_{d+1}(\lambda_d^*)}=2d,
  \qquad \lambda_d^*=2d\alpha_d.
\]
The growth constant is
\[
  b_d=\left(\frac{2d}{e}\right)^d
      \frac{e^{\lambda_d^*}\pi_{d+1}(\lambda_d^*)}{(\lambda_d^*)^{2d}}
     =\frac{(2d/e)^d}{d!\,(\lambda_d^*)^{d-1}(2d-\lambda_d^*)}.
\]
\begin{lemma}\label{lem:graph-exponent}
For every fixed $d\ge2$,
\[
|\mathcal G_k^{(d+1)}|=(b_d+o(1))^k k^{dk}.
\]
\end{lemma}
\begin{proof}
Put $m=dk-\binom{d+1}{2}$ and $\rho=2m/k$. For large $k$, let $\lambda_\rho$ be the unique
positive solution of $\lambda_\rho\pi_d(\lambda_\rho)/\pi_{d+1}(\lambda_\rho)=\rho$.
The enumeration theorem of de Panafieu and Ramos~\cite[Theorem~1]{depanafieu2015graphsdegreeconstraints} gives
\[
|\mathcal G_k^{(d+1)}|=\frac{(2m)!}{2^m m!}\,
\frac{(e^{\lambda_\rho}\pi_{d+1}(\lambda_\rho))^k}{\lambda_\rho^{2m}}\exp(o(k)).
\]
Since $\rho\to2d$ and $\lambda_\rho\to\lambda_d^*$, Stirling's formula gives
$\log|\mathcal G_k^{(d+1)}|=m\log k+k\log b_d+o(k)$. The claim follows since $(dk-m)\log k=o(k)$.
\end{proof}

\begin{proof}[Proof of Proposition~\ref{prop:counting-atoms}]
For $d=2,3$, take $u_d=U_d(a,\beta,x)$ in Lemma~\ref{lem:core-atomic-families}, with
\[
(\beta,a,x)=
\begin{cases}
(1/25,1/12,7/4),& d=2,\\
(1/7,1/6,5/2),& d=3.
\end{cases}
\]
For $d\ge4$, take $\beta_d=(d-2)/(2d)$ in Lemma~\ref{lem:atomic-families} and put
$u_d=1-\log((d+1)!)+\eta_d(\beta_d)$.
Thus $a_d(k)\le k^{dk}\exp((u_d+o(1))k)$ for every $d\ge2$, with the same bound for $t_d(k)$ when $d\ge4$.
By Lemma~\ref{lem:graph-exponent}, it suffices to show that $u_d<\log b_d$.

For $2\le d\le10$, the following rational bounds give $L_d<\lambda_d^*<L_d+10^{-8}$ and $\log b_d-u_d>\gamma_d$.
\[
\begin{array}{c|r|r@{\qquad}c|r|r@{\qquad}c|r|r}
 d&L_d&\gamma_d&d&L_d&\gamma_d&d&L_d&\gamma_d\\ \hline
 2&2.68799934&0.014&5&9.49611633&0.218&8&15.78402951&0.777\\
 3&5.07146970&0.093&6&11.62201083&0.421&9&17.83614211&0.898\\
 4&7.32170335&0.035&7&13.71478188&0.638&10&19.87556211&1.009
\end{array}
\]
We give the error bounds for this calculation.
The quantity $xf_d(x)-2d f_{d+1}(x)$ is negative at $L_d$ and positive at $L_d+10^{-8}$.
To check the signs, evaluate $f_j(x)=e^x-\sum_{i<j}x^i/i!$ using the exponential series through degree $200$.
Its positive tail is at most $x^{201}/(201!(1-x/202))$.
Substituting the resulting interval for $\lambda_d^*$ in the formula for $b_d$ gives the displayed lower bounds on $\log b_d-u_d$.
For the logarithms, scale each argument by a power of $2$ into $[1,2]$.
On this interval, with $z=(y-1)/(y+1)$, approximate $\log y$ by $2\sum_{j=0}^{89}z^{2j+1}/(2j+1)$ with error
at most $2z^{181}/(181(1-z^2))$.

Suppose now that $d\ge11$.
We first bound $h_d$ at the two endpoints defining $\eta_d(\beta_d)$.
Using $\log(1-2/d)\le-2/d$ and $\log(1+2/d)\ge2/(d+2)$ gives
\[
 h_d(\beta_d)-(7-d)\log 2+2
 \le\frac{6-4/d-12\log2}{d+2}<0.
\]
At $2\beta_d=1-2/d$, the bound $\log(1-2/d)\le-2/d-2/d^2$ gives
\[
 h_d(2\beta_d)\le-d+2+1/d+2\log(d/2)\le(7-d)\log2-2.
\]
For the last inequality, the difference between the right side and the middle expression is positive at $d=11$
and has derivative $1-\log2-2/d+1/d^2>0$ for $d\ge11$.
Consequently,
\[
u_d\le\log\frac{128}{e\,2^d(d+1)!}.
\]

For the lower bound on $b_d$, we first show that $\lambda_d^*\ge d+1$.
Put $m=d+1$ and let $X$ be Poisson with mean $m$.
For $0\le j<m$, the mass at $m+j$ is at least the mass at $m-1-j$, since their ratio equals $\prod_{i=1}^j
m^2/(m^2-i^2)$.
Hence $\Pr(X\ge m)\ge1/2$.
The Poisson recurrence and Stirling's inequality now give
\[
\mathbb E[X\mid X\ge m]=m+\frac{m\Pr(X=m-1)}{\Pr(X\ge m)}
\le m+2m\Pr(X=m)\le m+\sqrt{2m/\pi}\le 2d.
\]
The conditional mean increases with the Poisson parameter, so $\lambda_d^*\ge m$ and
$\pi_{d+1}(\lambda_d^*)\ge\pi_{d+1}(m)\ge1/2$.
Using $y-1-\log y\ge0$ with $y=\lambda_d^*/(2d)$ in the formula for $b_d$ gives
$\log b_d\ge d(1-\log(2d))-\log2$.
Combining the two rate bounds yields
\[
\frac{e^{u_d}}{b_d}\le\frac{256d^d}{e^{d+1}(d+1)!}
\le\frac{256}{e\sqrt{2\pi}(d+1)\sqrt d}<1.
\]
Here the second inequality follows from $d!\ge\sqrt{2\pi d}(d/e)^d$, and the last expression decreases with $d$ and is less than one at $d=11$.

We have proved $\log b_d-u_d>0$ for every fixed $d\ge2$.
Taking $\nu_d=(\log b_d-u_d)/2$ in the ratio of the two counts proves the proposition.
\end{proof}

\end{document}